\documentclass[11pt,a4paper,twoside]{article}
\usepackage{amsthm, amsfonts,amsmath, amssymb, color, xcolor, bm}

\definecolor{inscol}{rgb}{0.00,0.45,0.00}
\definecolor{delcol}{rgb}{0.75,0.00,0.00}

\usepackage[pagebackref,colorlinks=true]{hyperref}
\usepackage{verbatim}
\usepackage{eucal,url,amssymb,stmaryrd,enumerate,amscd,}
\usepackage{amsfonts,amsmath,amsthm,amssymb,amscd,enumerate,eucal,url,stmaryrd}
\usepackage[margin=1in]{geometry}

\newtheorem{theorem}{Theorem}
\newtheorem{corollary}{Corollary}
\newtheorem{definition}{Definition}
\newtheorem{example}{Example}
\newtheorem{lemma}{Lemma}
\newtheorem{proposition}{Proposition}
\newtheorem{remark}{Remark}

\begin{document}
	
	\title{Quasi-Statistical Manifolds and Einstein’s Nonsymmetric Geometry}
	
	\author{
		Miroslav Maksimovi\'c
		\footnote{Department of Mathematics, Faculty of Science and Mathematics, University of Pri\v stina in Kosovska Mitrovica, 38220 Kosovska Mitrovica, Serbia.
			e-mail: {\tt miroslav.maksimovic@pr.ac.rs}	}
		, 
		Milan Zlatanovi\'c
		\footnote{Department of Mathematics, Faculty of Science and Mathematics, University of Ni\v s, Vi\v segradska 33, 18000 Ni\v s, Serbia.
			\newline e-mail: {\tt zlatmilan@yahoo.com} }
		,
		Vladimir Rovenski
		\footnote{Department of Mathematics, University of Haifa, Mount Carmel, 3498838 Haifa, Israel.
			e-mail: {\tt vrovenski@univ.haifa.ac.il} }
	}
	
	\date{}
	
	\maketitle
	
	\abstract{
		We introduce and study weighted quasi-statistical manifolds, a class of geometric structures determined by a linear condition involving a (0,2)-tensor $h$, a scalar parameter $\alpha$, and an affine connection. This framework provides a common generalization of several important structures in differential geometry, including statistical manifolds, quasi-statistical manifolds, Codazzi structures, and statistical manifolds with torsion. We derive explicit expressions for the corresponding affine connections in terms of their torsion tensors and the covariant derivatives of the underlying tensors. Particular attention is devoted to the case of nonsymmetric (0,2)-tensors $G=g+F$, 
		where $g$ is the symmetric part of $G$,
		which naturally connects the theory with Einstein's nonsymmetric geometry. Within this setting, we establish characterizations of weighted quasi-statistical, Codazzi, and SMAT connections, obtain existence and uniqueness results, and investigate the relationships between these structures and nonsymmetric gravitational theory. Several examples illustrating the general theory are presented.
		
		\vskip1mm
		{\bf Keywords}: statistical manifold,
		weighted quasi-statistical manifold,
		nonsymmetric gravity,
		torsion
		
		\vskip1mm
		\textbf{Mathematics Subject Classifications (2020)}: 53B12, 53B05, 53B50, 53C15, 83D05
	}
	
	
	
	\section{Introduction}
	
	Information geometry studies families of probability distributions as differentiable manifolds carrying the Fisher information metric together with a pair of dual affine connections. Such manifolds equipped with a torsion-free connection with a totally symmetric covariant derivative of the metric tensor are called statistical \cite{Amari2016}. 
	Relaxing the two previous conditions concerning torsion and the symmetry of the covariant derivative of the metric tensor led to a generalization of statistical manifolds, resulting in {statistical manifolds admitting torsion} \cite{matsuzoe2010} and {quasi-statistical manifolds} \cite{matsuzoe2012}. These are not artificial
	generalizations: they find applications in quantum information geometry, in the theory of non-conservative estimating functions and pre-contrast functions
	\cite{henmi2011,henmi2019}, and in the geometry of affine distributions \cite{haba2021,matsuzoe2012}.
	
	A second, independent line of development follows Einstein's attempt at unified field theory, where the primary object is a manifold carrying a nonsymmetric (0,2)-tensor, see~\cite{Eisen}. 
	Connections on such manifolds have been studied in many papers (e.g., see \cite{IZ1,rz-2025,rst-63}), with particular attention paid to Einstein's metricity condition, i.e., the nonsymmetric gravitational theory (NGT). The (quasi-)statistical structures mentioned in the previous paragraph have not yet been studied on nonsymmetric Riemannian manifolds, which motivated us to extend these notions to such manifolds.
	
	The main purpose of this paper is to introduce and study a broad class of weighted quasi-statistical structures defined by a linear relation involving a tensor $h$, an affine connection $\nabla$, and a real parameter $\alpha$. This framework contains, as particular cases, statistical manifolds, statistical manifolds with torsion, Codazzi structures, quasi-statistical manifolds, and several classes of connections arising in nonsymmetric geometry. We derive explicit formulas for the associated affine connections in terms of their torsion tensors and the covariant derivatives of the underlying tensors, and we investigate the existence and uniqueness of such connections.
	Special attention is devoted to the case when $h$ is a nonsymmetric (0,2)-tensor. In this situation, we establish a connection between weighted quasi-statistical geometry and Einstein's nonsymmetric geometry. We obtain characterizations of weighted quasi-statistical, Codazzi, and SMAT structures, and analyze the relationships among them. Several examples are provided to illustrate the general theory and demonstrate its applicability.
	
	\smallskip
	
	The paper has five sections, including introduction and conclusion.
	In Section~\ref{sec2},
	we introduce weighted quasi-statistical manifolds and derive general formulas for the corresponding affine connections. 
	Section~\ref{sec3}
	is devoted to Codazzi connections and weighted statistical manifolds addmiting torsion.
	%
	In Section~\ref{sec4}, we study similar structures on nonsymmetric Riemannian manifolds and also discuss their relation to Einstein's nonsymmetric geometry. 
	In Sections~\ref{sec:4.1} and \ref{sec:4.2},
	Codazzi connections are described together with the induced covariant derivative of a 2-form, and the conditions when the connection is both an Einstein connection and Codazzi connection are examined. 
	Section~\ref{sec:4.3} is devoted to {weighted Codazzi connections} and weighted quasi-statistical connections. It is shown that Einstein's nonsymmetric geometry
	is an example of such manifolds, and we confirm with 
	examples that the converse is not true.

	\section{Preliminaries}\label{sec2}
	
	In this section, we recall some  facts about linear
	connections and introduce weighted quasi-statistical ma\-nifolds. We  fix the notation for $h$-dual connections and the difference tensor with respect to the Levi-Civita connection. We consider Codazzi connections, nonsymmetric Riemannian manifolds, and Einstein's metricity condition. 
	If $h$ is non-degenerate, for $\alpha=0$ we get $T^*=T$ for the torsion tensors of connections, and for $\alpha=2$, the weight in the Einstein's metricity condition, we get $T^*=-T$. 
	
	
	A~linear connection on a smooth manifold $M$ is an
	operator $\nabla:
	\mathfrak{X}_M\times\mathfrak{X}_M\to\mathfrak{X}_M$ such~that
	\[
	\nabla_{f X_1+X_2}Y = f\,\nabla_{X_1}Y +\nabla_{X_2}Y, \quad \nabla_X(f Y_1+Y_2) = f\,\nabla_XY_1 + X(f)\cdot Y_1 + \nabla_XY_2
	\]
	for any vector fields $X, Y, X_1, X_2, Y_1, Y_2$ and a smooth function $f$ on $M$.
	Generally, $\nabla$ has a torsion tensor of type (1,2), given by \(T(X,Y)=\nabla_XY-\nabla_YX-[X,Y]\). The curvature tensor of type (1,3)~is
	$$	
	{R} (X,Y)Z = {\nabla}_{X}{\nabla}_{Y} Z - {\nabla}_{Y}{\nabla}_{X} Z - {\nabla}_{[X,Y]} Z. 
	$$
	The covariant derivative of a $(p,k)$-tensor
	$S$, for $p=0,1$, is the $(p,k+1)$-tensor
	$\nabla S$ given by 
	\begin{equation}\label{E-nablaP-S0}
		(\nabla S)(Y,X_{1},\ldots,X_{k}) =
		\nabla_{Y}(S(X_{1},\ldots,X_{k}))
		-\sum\nolimits_{\,i=1}^{k}S(X_{1},\ldots,
		\nabla_{Y}X_{i},\ldots,X_{k}) .
	\end{equation}
	Denote the torsion (0,3)-tensor with respect to 
	a pseudo-Riemannian metric tensor $g$ by the same letter,
	\begin{equation*}
		T(X,Y,Z):=g(T(X,Y),Z).
	\end{equation*}
	For a linear connection $\nabla$ with torsion $T$, the following formula is true, see \cite[Eq.~(2.4)]{IZ1}: 
	\begin{align}\label{eq:IZ1}
		\notag 
		g(\nabla_XY, Z) - g(\nabla^g_XY, Z)  
		=&\,\frac12\Big(T(X,Y,Z) +T(Z,X,Y) -T(Y,Z,X)\Big) \\ 
		& -\frac12\Big((\nabla_X g)(Y,Z) 
		+(\nabla_Y g)(Z,X) -(\nabla_Z g)(Y,X)\Big).
	\end{align}
	
	\begin{definition}\rm
		Let $h\ne0$ be a
		(0,2)-tensor and $\nabla$ a linear connection with torsion tensor $T$ on a smooth manifold $M$. 
		The triple $(M,h,\nabla)$ will be called a \textit{weighted quasi-statistical manifold} if it satisfies
		\begin{equation}\label{eq:GQSM}
			(\nabla_X\,h)(Y,Z) - (\nabla_Y\,h)(X,Z) = 
			- \alpha\, h(T(X,Y),Z) \qquad 
			{\rm for\ some}\quad \alpha\in\mathbb{R}.
		\end{equation}	 
	\end{definition}
	
	\begin{remark}\label{Rem-01}\rm
		We have the following special cases of the structure \eqref{eq:GQSM}.
		\begin{itemize}
			\item[i)] For $\alpha=0$ and a pseudo-Riemannian metric $h$, the connection $\nabla$ is called \textit{Codazzi connection} \cite{peyghan2025}. Moreover, if $\nabla$ is  torsion-free, the triple $(M,h,\nabla)$ is called a \textit{statistical manifold}~\cite{Amari2016}. 
			\item[ii)] For $\alpha=1$ and a non-degenerate $h$, the triple $(M,h,\nabla)$ is called a \textit{quasi-statistical manifold} \cite{matsuzoe2012}. Moreo\-ver, if $h$ is a pseudo-Riemannian metric, 
			$(M,h,\nabla)$ is 
			a \textit{statistical manifold admitting torsion} 
			(SMAT)~e.g.~\cite{kim2023,matsuzoe2010}.
			SMAT generalize statistical manifolds and have applications in quantum information geometry \cite{matsuzoe2010} and in the theory of non-conservative estimating functions \cite{henmi2011,henmi2019}.
			
			\item[iii)]  For $\alpha=2$ and $h=g+F$, where
			$g$ is a pseudo-Riemannian metric and $F\ne0$ is skew-symmetric, the triple $(M,h,\nabla)$ generalizes an \textit{Einstein nonsymmetric manifold}, see \cite{rst-63}.
		\end{itemize}
	\end{remark}
	
	Based on Remark~\ref{Rem-01}\,iii), we include the Einstein nonsymmetric structure in the family of such structures. 
	
	In addition to connection $\nabla$, we can consider another affine connection $\nabla^*$ satisfying the relation
	\begin{equation}\label{eq:quasidualcon}
		Xh(Y,Z)=h(\nabla^*_X Y, Z) + h(Y,\nabla_X Z).
	\end{equation}
	{ A connection $\nabla^*$ satisfying \eqref{eq:quasidualcon} is called $h$-\textit{dual} for $\nabla$.}
	When $h$ is non-degenerate (e.g. when $h=g$ is a pseudo-Riemannian metric), $\nabla$ uniquely determines $\nabla^*$, and $\nabla^*$ is called \textit{quasi-dual} \cite{matsuzoe2012}, or \textit{left-conjugate}~\cite{tao2016}. 
	The concept of duality also extends to the case where a 2-form is used instead of $g$, see~\cite{fei2017}.
	
	The following assertion is proved in the same way as analogous results, 
	\cite[Eq. (2) and Proposition 1.1]{matsuzoe2012},
	but without the non-degeneracy assumption for $h$.
	
	\begin{proposition}
		\label{P-01}
		Let linear connections $\nabla$ and $\nabla^*$ satisfy \eqref{eq:quasidualcon} with respect to a $(0,2)$-tensor $h\ne0$. Then the following relations are true:
		\begin{align}\label{eq:RR}
			& h(R^*(X,Y)V,Z) =-h(V,R(X,Y)Z), \\ 
			\label{eq:TTqdual}
			& h(T^*(X,Y),Z)= h(T(X,Y),Z) + (\nabla_X h)(Y,Z)-(\nabla_Y h)(X,Z),
		\end{align}
		where $R,R^*$ and $T,T^*$ are curvature tensors and torsion tensors of $\nabla$ and $\nabla^*$.
	\end{proposition}
	
	\begin{remark}\rm \label{remdualcon}
		(i) Generally, for a non-degenerate $h$, we have $(\nabla^*)^*\ne\nabla$, while the equality holds when $h$ is skew-symmetric or symmetric. 
		When $h$  is symmetric, the quasi-dual connection reduces to a \textit{dual} one.  
		For degenerate $h$, an $h$-dual connection need not exist. If it exists, its non-uniqueness is governed by the left kernel of $h$.
		(ii) If $h=g$ is a pseudo-Riemannian metric,
		from \eqref{eq:quasidualcon} it follows that $(\nabla^*)^*=\nabla$.
		Also $\nabla = \nabla^*$ is true if and only if $\nabla$ is a metric connection, i.e. $\nabla g=0$.
		Moreover, if $\nabla$ is torsion-free, then $\nabla = \nabla^*$ holds if and only if $\nabla$ is the Levi--Civita connection $\nabla^g$.
		For $h=g$, equations \eqref{eq:TTqdual} and the~equality
		\begin{align}\label{eq:covderdual}
			\nabla^* g  = -\nabla g
		\end{align}
		for dual connections $\nabla$ and $\nabla^*$
		are proven in \cite[Lemmas 1 and 2]{blaga2022}.
	\end{remark}
	
	Based on the relations \eqref{eq:GQSM} and \eqref{eq:TTqdual}, the following theorem can be easily proven.
	
	\begin{theorem}\label{thmTT}
		{
			Let linear connections $\nabla$ and $\nabla^*$ satisfy \eqref{eq:quasidualcon} with respect to a $(0,2)$-tensor $h\ne0$.
			Then $(M,h,\nabla)$ is a {weighted quasi-statistical manifold} if and only if torsion tensors of $\nabla$ and
			$\nabla^*$ satisfy}
		\begin{equation}\label{eqTT-2}
			h(T^*(X,Y),Z)=  (1-\alpha) h(T(X,Y),Z).
		\end{equation}
		Moreover, if $h$ is non-degenerate, then 
		\begin{equation}\label{eqTT}
			T^*(X,Y) = (1-\alpha)\,T(X,Y).
		\end{equation}
	\end{theorem}
	
	\begin{proof} Assume that $(M,h,\nabla)$ is a weighted quasi-statistical manifold. Then \eqref{eq:GQSM} is satisfied.
		On the other hand, by Proposition~\ref{P-01}, the torsion tensors of $\nabla$ and its $h$-dual connection $\nabla^*$ satisfy 
		\[ 
		h(T^*(X,Y),Z) = h(T(X,Y),Z) + (\nabla_Xh)(Y,Z) - (\nabla_Yh)(X,Z). 
		\] 
		Substituting the weighted quasi-statistical condition into the above identity, we obtain \eqref{eqTT-2}.
		
		Conversely, suppose that \eqref{eqTT-2} is satisfied.
		Using again Proposition~\ref{P-01}, we obtain 
		\[ 
		(1-\alpha)\,h(T(X,Y),Z) = h(T(X,Y),Z) + (\nabla_Xh)(Y,Z) - (\nabla_Yh)(X,Z), 
		\] 
		and therefore \eqref{eq:GQSM} is satisfied.
		Thus $(M,h,\nabla)$ is a weighted quasi-statistical manifold. Finally, if $h$ is non-degenerate, then from \eqref{eqTT-2} we obtain
		\[ 
		h\bigl(T^*(X,Y)-(1-\alpha)T(X,Y),Z\bigr)=0 
		\] 
		for every vector field $Z$. By the non-degeneracy of $h$,
		we conclude that \eqref{eqTT} is true.
	\end{proof}
	
	The previous statement is a generalization of 
	Proposition 7.1 in \cite{matsuzoe2010} (see also 
	Proposition 1.3 in \cite{matsuzoe2012}).
	
	\begin{theorem}
		Let $G=g+F$, where $g\ne0$ is a pseudo-Riemannian metric and $F$ is a $2$-form. 
		Suppose that linear connections $\nabla$ and $\nabla^*$ satisfy \eqref{eq:quasidualcon} with respect to $g$,
		and \eqref{eq:GQSM} with $h=G$ holds. Then 
		\begin{align}\label{E-G-alpha} 
			\notag
			g(T^{*}(X,Y),Z) =&\, (1-\alpha)\,g(T(X,Y),Z) \\
			&-(\nabla_X F)(Y,Z) +(\nabla_Y F)(X,Z)-\alpha\,F(T(X,Y),Z).
		\end{align} 
		In this case, \eqref{eqTT} is true if and only if 
		\eqref{eq:GQSM} with respect to $F$ is true, that is, $F$ satisfies: 
		\begin{equation}\label{eq:codazzi-F}
			(\nabla_X F)(Y,Z)-(\nabla_Y F)(X,Z) = -\alpha\,F(T(X,Y),Z) \quad \text{for all } X, Y, Z \in \mathfrak{X}_M .
		\end{equation}
	\end{theorem}
	
	\begin{proof}
		Since $\nabla$ and $\nabla^*$ satisfy \eqref{eq:quasidualcon} with respect to $g$, Proposition~\ref{P-01} yields 
		\begin{equation}\label{E-E1} 
			g(T^{*}(X,Y),Z) = g(T(X,Y),Z) + (\nabla_Xg)(Y,Z) - (\nabla_Yg)(X,Z). 
		\end{equation} 
		Since $G=g+F$, condition \eqref{eq:GQSM} is equivalent to 
		\[ 
		(\nabla_Xg)(Y,Z)-(\nabla_Yg)(X,Z) = -\alpha\,g(T(X,Y),Z) -\alpha\,F(T(X,Y),Z) -(\nabla_XF)(Y,Z) +(\nabla_YF)(X,Z). 
		\] 
		Substituting this identity into \eqref{E-E1}, we obtain 
		\[ 
		g(T^{*}(X,Y),Z) = (1-\alpha)\,g(T(X,Y),Z) -\alpha\,F(T(X,Y),Z) -(\nabla_XF)(Y,Z) +(\nabla_YF)(X,Z),
		\]
		which proves \eqref{E-G-alpha}. Finally, \eqref{eqTT} holds if and only if the correction term in \eqref{E-G-alpha} vanishes, namely, 
		\[ 
		-\alpha\,F(T(X,Y),Z) -(\nabla_XF)(Y,Z) +(\nabla_YF)(X,Z) =0.
		\]
		Rearranging, we get \eqref{eq:codazzi-F}. 
	\end{proof}
	
	Denote by $\nabla^g$ the Levi-Civita connection of a pseudo-Riemannian metric $g$.
	By \eqref{eq:quasidualcon} we have $\nabla^{g*}=\nabla^g$.
	
	The~\emph{difference} (or \textit{distorsion}) tensor 
	\(K\) (of type (1,2)) of a linear connection $\nabla$ and
	$\nabla^g$ is given~by
	\begin{equation}\label{eq:contorsion-def}
		K_X Y := \nabla_X Y - \nabla^g_X Y,
	\end{equation}
	and $K$ is called the \textit{contorsion tensor}
	in Riemann-Cartan geometry, that is, $\nabla g=0$. 
	
	Denote the difference (0,3)-tensor with respect to $g$ by the same letter, $K(X,Y,Z):=g(K_X Y, Z)$.
	
	Based on $\nabla^gg=0$ and definitions \eqref{E-nablaP-S0} and \eqref{eq:contorsion-def}, the following lemma can be easily proven.
	
	\begin{lemma}\label{L-001}
		For any pseudo-Riemannian metric $g$ and a linear connection $\nabla$ with torsion $T$ we have
		\begin{align}
			\label{E-T-K}
			T(X,Y) &= K_XY - K_YX, \\
			\label{E-g-K}
			(\nabla_Xg)(Y,Z) &= -K(X,Y,Z) - K(X,Z,Y).
		\end{align} 
	\end{lemma}
	
	\begin{remark}\label{rem:statistical-K}\rm
		Generally, the difference tensor $K(X,Y,Z)$ is not symmetric with respect to any two vectors.  If $\nabla$
		is statistical, see Section~\ref{sec:3.2}, then comparing equations \eqref{eq:statisticalcon} and \eqref{eq:contorsion-def}, we find $\nabla g=-2K$, and therefore $K(X,Y,Z)$ is totally symmetric.
		For other symmetry properties of the difference tensor
		$K$, see \cite{rov2026a,rov2026b}, where
		Einstein connections were studied, see Section~\ref{sec:4.1}. 
		In particular, $K(X,Y,Z)=-K(X,Z,Y)$ is equivalent to $\nabla g=0$, while $K(X,Y,Z)=-K(Y,X,Z)$ characterizes special Einstein connections, i.e., the symmetric part of $\nabla$ coincides with  $\nabla^g$. If both equalities hold, then $K$ is totally skew-symmetric.
	\end{remark}

	\section{Statistical Manifolds}
	\label{sec3}
	
	In this section, we study the connection \eqref{eq:GQSM} with arbitrary $\alpha$ and $\alpha=0$, see Remark~\ref{Rem-01}, for $h=g$.

	\subsection{Weighted Statistical Manifolds Admitting Torsion}
	
	In this subsection, we study \eqref{eq:GQSM} for $h=g$ and an arbitrary weight $\alpha\in\mathbb R$. Such a connection generalizes Codazzi (for $\alpha=0$)
	and SMAT (for $\alpha=1$) connections,
	see Remark~\ref{Rem-01}.
	
	\begin{definition}
		The triple $(M,g,\nabla)$ is called a \textit{weighted statistical manifold admitting torsion} if the connection $\nabla$ with torsion tensor $T$ satisfies
		\begin{equation}\label{eq:SMAT-coda}
			(\nabla_X\,g)(Y,Z) - (\nabla_Y\,g)(X,Z) = - \alpha\, g(T(X,Y),Z), \qquad \alpha\in\mathbb{R}.
		\end{equation}
		A connection $\nabla$ satisfying \eqref{eq:SMAT-coda} is called a \textit{weighted SMAT-connection}.
	\end{definition}
	
	From Lemma \ref{L-001} and equation \eqref{eq:SMAT-coda}, the difference $(0,3)$-tensor $K$ of a weighted SMAT-connection satisfies the linear equation
	\begin{equation}\label{eq:SMAT-cod-Ka}
		K(Y,Z,X)-K(X,Z,Y)=(1-\alpha)\big(K(X,Y,Z)-K(Y,X,Z)\big)=(1-\alpha)\,T(X,Y,Z).
	\end{equation}
	The cyclic sum of \eqref{eq:SMAT-coda} yields
	\begin{equation}\label{eq:ttcyclicsyma}
		\alpha\,\big(T(X,Y,Z)+T(Y,Z,X)+T(Z,X,Y)\big)=0 .
	\end{equation}
	For $\alpha\ne0$, the torsion satisfies the cyclic identity 
	\begin{equation}\label{eq:ttcyclicsym}
		T(X,Y,Z)+T(Y,Z,X)+T(Z,X,Y)=0.
	\end{equation}
	If we assume that the torsion tensor is a 3-form, i.e.  $T(X,Y,Z)=-T(X,Z,Y)$ is satisfied, then, since cyclic permutations preserve the 3-form, and based on  \eqref{eq:ttcyclicsym}, we have 
	$T=0$, and then $K_XY=K_YX$.
	
	\begin{theorem}
		Let $(M,g)$ be a pseudo-Riemannian manifold, 
		and $\nabla$ be a connection with a torsion $T$. Then a weighted SMAT-connection $\nabla$  is uniquely determined by its torsion tensor $T$ and by $\nabla g$, by the equation
		\begin{align}\label{E-Th004a}
			2\,g(\nabla_XY,Z) = 2\,g(\nabla^g_XY,Z) + T(X,Y,Z)+T(Z,X,Y)-(1-\alpha)\,T(Y,Z,X) - (\nabla_X\,g)(Y,Z),
		\end{align}
		{
			and the difference $(0,3)$-tensor satisfies \eqref{eq:SMAT-cod-Ka}}. Additionally, if $\alpha\ne0$, then \eqref{E-Th004a} takes the form
		\begin{equation}\label{E-Th004a2}
			2\,g(\nabla_XY,Z) = 2\,g(\nabla^g_XY,Z) -(2-\alpha)\,T(Y,Z,X) - (\nabla_X\,g)(Y,Z),
		\end{equation}
		its difference $(0,3)$-tensor satisfies the linear equation
		\begin{equation*}
			K(X,Y,Z)-K(X,Z,Y)+(2-\alpha)\big(K(Y,Z,X)-K(Z,Y,X)\big)=0,
		\end{equation*}
		and the torsion tensor satisfies the cyclic identity \eqref{eq:ttcyclicsym}.
	\end{theorem}
	\begin{proof}
		Equation \eqref{E-Th004a} is obtained by using  \eqref{eq:SMAT-coda} in \cite[Eq.~(2.4)]{IZ1}. Equation \eqref{E-Th004a2} is obtained by using  \eqref{eq:ttcyclicsyma} in \eqref{E-Th004a}.
	\end{proof}
	
	Equation \eqref{eq:quasidualcon} with $h=g$ implies that 
	$$
	g(\nabla^{*}_XY,Z)=g(\nabla^g_XY,Z)-K(X,Z,Y),
	$$ 
	and for the dual connection $\nabla^*$, we have $\nabla^{*}-\nabla^g=K^{*}$, where
	\[
	K^{*}(X,Y,Z)=-K(X,Z,Y).
	\] 
	
	\begin{theorem}
		Let $\nabla$ be a weighted SMAT-connection of weight $\alpha$ and $\nabla^*$ its dual connection. If $\alpha\ne1$, then $\nabla^*$ is a weighted SMAT-connection of weight $ \alpha^*=\frac{\alpha}{\alpha-1}.$ In particular, the map $\alpha\mapsto\alpha^*$ is an involution for $\alpha^*\ne1$, i.e. $(\alpha^*)^*=\alpha$ holds, and its fixed points are $\alpha=0$ and $\alpha=2$.
	\end{theorem}
	
	\begin{proof}
		Using \eqref{eq:covderdual} and \eqref{eqTT} in \eqref{eq:SMAT-coda} we have 
		$$(\nabla^*_Xg)(Y,Z)-(\nabla^*_Yg)(X,Z)=\alpha\,T(X,Y,Z)=-\frac{\alpha}{\alpha-1}\,T^*(X,Y,Z),$$
		which means that connection $\nabla^*$ is a weighted SMAT-connection of weight $\alpha^*=\frac{\alpha}{\alpha-1}$. 
		For $\alpha\ne1$ we get
		$$(\alpha^*)^*=\frac{\alpha^*}{\alpha^*-1}=\alpha,$$
		which means that the map $\alpha\mapsto\alpha^*$ is  an involution (which is in accordance with $(\nabla^*)^*=\nabla$ of Remark \ref{remdualcon}ii). 
		The fixed points of this mapping are $\alpha=0$ and $\alpha=2$, i.e. $\alpha^*=\alpha$ holds for $\alpha=0$ and $\alpha=2$.
	\end{proof}
	
	Based on Theorem \ref{thmTT}, with $h=g$, the dual connection $\nabla^*$ of a weighted SMAT-connection $\nabla$ has torsion $T^*=(1-\alpha)\,T$. From here we see that for $\alpha=1$ we obtain the well-known statement that the dual connection for a SMAT connection is torsion-free (see \cite{matsuzoe2010}).
	
	For $\alpha=1$ in \eqref{eq:SMAT-coda} we obtain SMAT-connections. In this case \eqref{eq:SMAT-coda} reads as 
	\begin{equation}\label{eq:SMAT-cod-K}
		K(X,Z,Y)=K(Y,Z,X) ,
	\end{equation}
	and, by \eqref{E-Th004a2}, a SMAT-connection is determined by 
	\eqref{E-Th004a} with $\alpha=1$,
	while \eqref{eq:SMAT-cod-Ka} reduces to~\eqref{eq:SMAT-cod-K}.
	
	\begin{example}\label{exSSnm1b}\rm
		i) It can be easily verified that the  connection 
		\begin{equation}\label{eqSSnma}
			\nabla_XY=\nabla^g_XY+\pi(Y)X+(\alpha-1)\,g(X,Y)P
			\quad\Longleftrightarrow\quad
			K_XY=\pi(Y)X+(\alpha-1)\,g(X,Y)P,
		\end{equation}
		satisfies \eqref{eq:SMAT-coda}, i.e. $(M,g,{\nabla})$ is a weighted SMAT, where $\pi$ is a $1$-form with $P=\pi^\sharp$. A torsion tensor of this connection is given by $T(X,Y)=\pi(Y)X-\pi(X)Y$, which means that this is a semi-symmetric type of weighted SMAT-connection. For $\alpha=0$ we have a semi-symmetric metric connection \cite{pak1969}, and for $\alpha=1$ we have a semi-symmetric non-metric connection \cite{agashe1992}, which represents a SMAT connection.
		
		The dual connection $\nabla^*$ of $\nabla$ is determined using equation \eqref{eq:quasidualcon} with $h=g$ and is given by 
		\begin{equation}\label{eq:dualproja}
			\nabla^*_XY=\nabla^g_XY
			-\big((\alpha-1)\pi(Y)X+g(X,Y)P\big),
			\quad\Longleftrightarrow \quad
			K^*_XY = -\big((\alpha-1)\pi(Y)X+g(X,Y)P\big),
		\end{equation}
		from which it follows
		$$
		(\nabla^*_Xg)(Y,Z) - (\nabla^*_Yg)(X,Z)
		= \alpha\big(\pi(Y)g(X,Z)-\pi(X)g(Y,Z)\big).
		$$
		For $\alpha=1$, the data $(M,g,\pi,\nabla^*)$ is known as a semi-Weyl manifold (see \cite{matsuzoe2001}). Also, according to \eqref{eq:dualproja}, for  $\alpha=1$, connections $\nabla^*$ and $\nabla^g$ are dual-projectively equivalent (see \cite{ivanov1995}).  
		
		ii) Consider the two-parameter family of normal distributions
		$M=\{N(\mu,\sigma^2):\mu\in\mathbb R,\ \sigma>0\}$.
		Its Fisher information metric (i.e. Fisher-Rao metric) with respect to the coordinates $(\mu,\sigma)$ is given by
		$g=\frac{1}{\sigma^2}\,\mathrm{d}\mu^2+
		\frac{2}{\sigma^2}\,\mathrm{d}\sigma^2$.
		We choose the 1-form $\pi$ in the form
		$\pi=\mathrm{d}(\log\sigma)$.
		If we assume for this model that 
		$$P=a \frac{\partial}{\partial \mu} + b \frac{\partial}{\partial \sigma},$$
		then we obtain 
		$ \frac{a}{\sigma^2}=0$ and $\frac{2b}{\sigma^2}=\frac{1}{\sigma}$.
		Thus we have
		$P=\frac{\sigma}{2}\frac{\partial}{\partial\sigma}$.
		Given that we have
		$\pi \big(\frac{\partial}{\partial\mu}\big) = 0$
		and $\pi\big(\frac{\partial}{\partial \sigma}\big) = \frac{1}{\sigma}$,
		hence for \eqref{eqSSnma} we get
		$T\big(\frac{\partial}{\partial\mu},
		\frac{\partial}{\partial\sigma}\big)
		=\frac1{\sigma}\frac{\partial}{\partial\mu}$ and 
		$$
		\nabla_{\partial_\mu}\partial_\mu=\frac{\alpha}{2\sigma}\,\partial_\sigma,\qquad
		\nabla_{\partial_\mu}\partial_\sigma=0,\qquad
		\nabla_{\partial_\sigma}\partial_\mu=-\frac1\sigma\,\partial_\mu,\qquad
		\nabla_{\partial_\sigma}\partial_\sigma=\frac{\alpha-1}{\sigma}\,\partial_\sigma .
		$$
		Consequently, the Gaussian statistical manifold equipped with its Fisher information metric admits an explicit nontrivial weighted SMAT structure. Thus, this
		statistical model provides a simple example of a torsionful extension of the usual Fisher statistical geometry.
		
		iii) If $\phi$ is a self-adjoint $(1,1)$-tensor,
		$\eta$ is a $1$-form and $\xi=\eta^\sharp$, then the connection
		\[
		\nabla_XY=\nabla^g_XY+\eta(Y)\phi X + (\alpha-1)\,g(\phi X,Y)\,\xi
		\quad\Longleftrightarrow \quad
		K_XY = \eta(Y)\phi X + (\alpha-1)\,g(\phi X,Y)\,\xi,
		\]
		is a weighted SMAT-connection with torsion $T(X,Y)=\eta(Y)\phi X-\eta(X)\phi Y$, i.e. this is an example of a quarter-symmetric type of weighted SMAT connection. For $\alpha=1$, the connection $\nabla$ becomes SMAT, see~\cite{blaga2022}.
		The same applies to a Norden structure, see  \cite[Proposition~6]{blaga2022}.
		Also, we can take $\phi=Q$ for a weak metric structure $(f,Q,\eta,\xi)$,
		where $Q=-f^2+\eta\otimes\xi$, see \cite{rov-survey24}. On the other hand, for $\phi=I$, the connection $\nabla$ reduces to   \eqref{eqSSnma}.
	\end{example}
	
	\begin{remark}\rm i)
		In some papers, the notions \textit{quasi-statistical manifold} and \textit{statistical manifold admitting torsion} are identified, but in \cite{matsuzoe2012}, an arbitrary non-degenerate (0,2)-tensor $h$ is used for {quasi-statistical manifold}, and the pseudo-Riemannian metric tensor $g$ is used for SMAT. 
		
		ii) Since the cyclic identity \eqref{eq:ttcyclicsym} holds for $\alpha\ne0$, it is clear that it also applies to the torsion tensor of the SMAT-connection.
	\end{remark}

	\subsection{Codazzi Connections}
	\label{sec:3.2}
	
	A linear connection $\nabla$ on a pseudo-Riemannian manifold $(M,g)$ is called a \textit{Codazzi connection}
	if the covariant derivative of the metric tensor $g$ satisfies the following equation, e.g., \cite{Amari2016}:
	\begin{equation}\label{eq:codazzicon}
		(\nabla_Z\,g)(X,Y)=(\nabla_X g)(Z,Y) \quad \text{for all } X, Y, Z \in \mathfrak{X}_M .
	\end{equation}
	As a consequence, the tensor $\nabla g$ is completely symmetric in all three variables, that is,
	\begin{equation*}
		(\nabla_Z g)(X,Y) = (\nabla_X g)(Z,Y) = (\nabla_Y g)(X,Z),
	\end{equation*}
	
	\begin{proposition}\label{thm:codazzicon}
		A Codazzi connection $\nabla$ on a pseudo-Riemannian manifold $(M,g)$ is uniquely determined by its torsion tensor $T$ and the derivative of metric $\nabla g$ by the equation
		\begin{align}\label{eqCod}
			2\,g(\nabla_XY,Z) = 2\,g(\nabla^g_XY,Z) 
			+ T(X,Y,Z) + T(Z,X,Y)-T(Y,Z,X) - (\nabla_X\,g)(Y,Z),
		\end{align}
		in this case, 
		the difference $(0,3)$-tensor satisfies the following linear equation: 
		\begin{equation}\label{eqCod-K} 
			K(Z,X,Y) +K(Z,Y,X) 
			= K(X,Z,Y) +K(X,Y,Z)  .
		\end{equation}
	\end{proposition}
	
	\begin{proof}
		The statement with \eqref{eqCod} follows from \eqref{eq:codazzicon} and \cite[Eq.~(2.4)]{ivanov1995}.
		Using \eqref{E-T-K} and \eqref{E-g-K}, \eqref{eq:codazzicon} can be rewritten as 
		\eqref{eqCod-K} for $K$.
		Note that applying Lemma~\ref{L-001} to \eqref{eqCod} gives the first equality of~\eqref{eqCod-K}.
	\end{proof}
	
	Given that the Codazzi connection is obtained from \eqref{eq:GQSM} for $\alpha=0$ and $h=g$, based on Theorem~\ref{thmTT} we obtain the following consequence.
	
	\begin{corollary}
		A Codazzi connection and its dual connection have the same torsion tensor.
	\end{corollary}
	
	Connections with a totally skew-symmetric torsion tensor occur naturally on manifolds with special geometric structures, such as almost Hermitian, almost contact, \(G_2\) and \(\mathrm{Spin}(7)\) manifolds. Such connections also have important applications in mathematical physics, especially in string theory.
	
	\begin{corollary}\label{thm:codazzicon3-form}
		Let $(M,g)$ be a pseudo-Riemannian manifold, 
		and $\nabla$ be a connection having a 3-form torsion tensor $T$. Then a Codazzi connection $\nabla$ is uniquely determined by \eqref{eq:codazzicon} and the following equation: 
		\begin{align*}
			2\,g(\nabla_XY,Z)=2\,g(\nabla^g_XY,Z) 
			+ T(X,Y,Z) - (\nabla_X\,g)(Y,Z),
		\end{align*}
		in this case, 
		the difference $(0,3)$-tensor satisfies the following linear equations:
		\begin{align*}
			K(Z,Y,X) = K(Y,X,Z) = K(X,Z,Y).
		\end{align*}
	\end{corollary}
	
	According to the previous statement, for different properties and forms of the torsion tensor and the covariant derivative of $g$, we can construct different types of Codazzi connections. 
	If the torsion tensor is 
	\[
	T(X,Y)=\pi(Y)X-\pi(X)Y,
	\]
	where $\pi$ is a 1-form, then a connection $\nabla$ is called \textit{semi-symmetric}, and if 
	\[
	T(X,Y)=\pi(Y)\phi X-\pi(X)\phi Y,
	\]
	where $\phi$ is a (1,1)-tensor, then $\nabla$ is called \textit{quarter-symmetric}.
	
	\begin{example}\label{Ex-01}\rm
		i) If we take \begin{equation}\label{eq:covdergCodazzi}
			(\nabla_X g)(Y,Z) = \pi(X)g(Y,Z)+\pi(Y)g(X,Z)+\pi(Z)g(X,Y),
		\end{equation} then $\nabla$ is a Codazzi connection, i.e. the equation \eqref{eq:codazzicon} holds, where $\pi$ is a 1-form. 
		
		Let us assume that $\nabla$ is a semi-symmetric connection, i.e. that its torsion tensor has the form $T(X,Y)=\pi(Y)X-\pi(X)Y$. Based on these conditions and applying Proposition~\ref{thm:codazzicon}, we obtain
		$$ 
		2\,K_XY = \pi(Y)X - \pi(X)Y - 3\,g(X,Y)\pi^\sharp,
		$$
		We will call this connection a
		\textit{Codazzi type of semi-symmetric non-metric connection}.
		
		ii) If the torsion tensor is totally skew-symmetric in the form $T=\mathrm{d}F$, where $\mathrm{d}F$ denotes exterior derivative of a 2-form $F$ (with respect to the Levi-Civita connection), and if the covariant derivative of $g$ is given by \eqref{eq:covdergCodazzi}, then the Codazzi connection with a 3-form torsion tensor is given by the following equation:
		$$ 	
		2\,K(X,Y,Z) = \mathrm{d}F(X,Y,Z) -\pi(X)g(Y,Z) -\pi(Y)g(X,Z) -\pi(Z)g(X,Y).$$    
	\end{example}
	
	\begin{remark}\rm
		Taking an appropriate torsion tensor, as in Example~\ref{Ex-01}\,i), we get a \textit{Codazzi type of quarter-symmetric non-metric connection}, or \textit{Codazzi connection with totally skew-symmetric torsion tensor}.
	\end{remark}
	
	\begin{definition}\rm
		A linear connection ${\nabla}$ on a pseudo-Riemannian manifold $(M,g)$ is said to be \textit{statistical} if it is Codazzi and torsionless, i.e. $T=0$. 
		In this case, the triple $(M,g,\nabla)$ is called a \textit{statistical manifold}.
	\end{definition}
	
	This structure plays a fundamental role in information geometry and the theory of statistical connections, enabling a deep relationship between the geometric properties of the metric and the statistical properties of models. 
	The Levi-Civita connection~$\nabla^g$ is a trivial example of a statistical connection. 
	
	\begin{proposition}\label{cor:statisticalcon}
		A statistical connection $\nabla$ on a pseudo-Riemannian manifold $(M,g)$ is uniquely determined by \eqref{eq:codazzicon} and the following equation: 
		\begin{equation}\label{eq:statisticalcon}
			2\,g(\nabla_XY,Z) = 2\,g(\nabla^g_XY,Z)	-(\nabla_X\,g)(Y,Z),
		\end{equation}
		and its difference $(0,3)$-tensor $K$ is totally symmetric.
	\end{proposition}
	
	\begin{proof}
		This follows from Proposition~\ref{thm:codazzicon} and $T=0$.    
	\end{proof}
	
	\begin{example}\rm
		i) Let us assume that the covariant derivative of the tensor g is given by equation \eqref{eq:covdergCodazzi} and that connection $\nabla$ is symmetric, i.e. $T=0$. Then from Proposition~\ref{cor:statisticalcon} it follows
		$$
		2\,K_XY 
		=-\pi(X)Y-\pi(Y)X-g(X,Y)P.
		$$
		Therefore, this connection $\nabla$ is statistical, and  $(M,g,\nabla)$ is a statistical manifold.
		
		ii) The general form of a statistical connection generated by  one vector $P$ is given by equation, see~\cite{lehel2025a},
		$$ 	
		K_XY =a(\pi(X)Y+\pi(Y)X+g(X,Y)P) +b\,\pi(X)\pi(Y)P, \;\; a,b\in\mathbb{R}. 
		$$
	\end{example}
	
	In statistical manifolds, the dual connection introduced by Amari \cite{Amari2016} plays an important role.
	
	Based on the equation \eqref{eq:covderdual}, we see that if $\nabla$ is a Codazzi (statistical) connection, then
	$\nabla^*$ is also a Codazzi (statistical) connection (see \cite{Amari2016}). Equation \eqref{eq:RR} (with $h=g$) implies that a manifold is flat with respect to $\nabla$ if and only if it is flat with respect to its dual connection $\nabla^*$.

	\subsection{Nonsymmetric Gravitational Theory (NGT)}
	
	Let $(M,G=g+F)$ be a nonsymmetric Riemannian manifold,
	where $G$ is a nonsymmetric (0,2)-tensor, $g$ is a pseudo-Riemannian metric and $F\ne0$ is a skew-symmetric $(0,2)$-tensor (called the fundamental $2$-form). We have
	\begin{equation}\label{metric}
		2\,g(X,Y)=G(X,Y)+G(Y,X), \quad 2\,F(X,Y)=G(X,Y)-G(Y,X).
	\end{equation}
	Therefore, we obtain a (1,1)-tensor ${f}\ne0$ 
	determined by
	\begin{equation}\label{E-def-f}
		g(X, fY) = F(X,Y)\qquad (X, Y \in \mathfrak{X}_M).
	\end{equation}
	Since $F$ is skew-symmetric, the tensor ${f}$ is also skew-symmetric, i.e.
	$g({f}X, Y) = -g(X,{f}Y)$.
	For different forms of the tensor $f^2$, we have different examples of nonsymmetric Riemannian manifolds (see \cite{IZ1,rz-2025}).
	
	\begin{remark}\rm
		If $G=g+F$, where $g>0$ is a Riemannian metric and $F$ is skew-symmetric, then $G(X,X)=g(X,X)>0$ for $X\ne0$, hence $G$ is non-degenerate.
		For an indefinite $g$ this may fail: for $G=g+F$
		with $g=\mathrm{diag}(1,-1)$ and $F(e_1,e_2)=1$ one has $\det G=0$. Since $G(X,Y)=g(X,(I+f)Y)$, we have
		$\det G=\det g\cdot\det(I+f)$.
		Thus, $G$ is non-degenerate if and only if
		$-1$ is not an eigenvalue of $f$.
	\end{remark}
	
	\begin{definition}\rm
		Let $(M,G=g+F)$ be a nonsymmetric Riemannian manifold. A connection  satisfying \eqref{eq:codazzicon} for the symmetric part $g$ of $G$ is called a \textit{Codazzi connection} on a nonsymmetric Riemannian manifold.
	\end{definition}
	
	\begin{theorem}[\cite{rz-2025}] \label{T-gstat}
		Let $(M,G=g+F)$ be a nonsymmetric Riemannian manifold equipped with a Codazzi connection $\nabla$ with a torsion tensor $T$. Then $\nabla$  is uniquely determined by its torsion tensor $T$ and by $\nabla g$, by the equation \eqref{eqCod}, and the difference $(0,3)$-tensor satisfies the linear equations \eqref{eqCod-K}.
		We also have
		\begin{align*}
			2(\nabla_XF)(Y,Z) =&\, 2(\nabla^g_XF)(Y,Z) 
			-T(X,Y,fZ)-T(Z,X,fY)\\
			&- T(fZ,X,Y)-T(fZ,Y,X)-T(X,fY,Z)-T(Z,fY,X)\\
			&- (\nabla_Zg)(fY,X) +(\nabla_Yg)(fZ,X),
		\end{align*}
		or, using the difference $(0,3)$-tensor,
		\begin{align*}
			2(\nabla_XF)(Y,Z) =&\, 2(\nabla^g_XF)(Y,Z) 
			-K(fZ,X,Y)+K(X,fZ,Y) -K(fZ,Y,X) \\
			& -K(X,fY,Z)+K(fY,X,Z) +K(fY,Z,X)-K(X,Y,fZ)+K(X,Z,fY).
		\end{align*}
	\end{theorem}
	
	\begin{example}\rm
		i) In the sense of Eisenhart's definition, see~\cite{Eisen}, a nonsymmetric Riemannian manifold is a differentiable manifold equipped with a nonsymmetric basic $(0,2)$-tensor \( G = g + F \), with a linear connection explicitly defined by the equality	
		\begin{align}\label{EisCon}
			\notag
			2\,g(\nabla_X Y, Z) =&\ X G(Y, Z) + Y G(Z, X) - Z G(Y, X) \\ 
			\notag
			&\, -G([Y,Z],X)+G(Y,[Z,X])+G(Z,[X,Y]) \\
			=&\ 2\,g(\nabla^g_XY, Z) + \mathrm{d}F(X, Y, Z).
		\end{align}
		Using \eqref{EisCon}, we obtain the following:
		\begin{align}\label{EinProp}
			g(\nabla_X Y, Z) + g(Y, \nabla_X Z) =Xg(Y,Z).
		\end{align}
		In view of \eqref{EinProp}, the covariant derivative of the metric $g$ is the following:
		\begin{align*}
			(\nabla_X g)(Y,Z) =X(g(Y,Z)) -g(\nabla_XY,Z) -g(Y,\nabla_XZ) =X(g(Y,Z))-X(g(Y,Z))=0.
		\end{align*}
		Thus, $\nabla g=0$. The torsion (0,3)-tensor $T$ is totally skew-symmetric and is given by 
		$T(X,Y,Z)=\mathrm{d}F(X,Y,Z)$.
		Hence, Eisenhart's connection \eqref{EisCon} on a nonsymmetric Riemannian manifold is a metric Codazzi connection.
		
		ii) Let the covariant derivative of the tensor $g$ be given by \eqref{eq:covdergCodazzi} and the torsion tensor be given by
		\begin{equation*}
			T(X,Y)=\pi(Y)fX-\pi(X)fY,
		\end{equation*}
		where $\pi$ is a 1-form with an associated vector $P=\pi^\sharp$. Then by  Theorem~\ref{T-gstat} we obtain
		$$ 	
		2\,\nabla_XY=2\,\nabla^g_XY -2\,\pi(X)fY  
		-\big(\pi(X)Y +\pi(Y)X +g(X,Y)P\big).
		$$
		This is a Codazzi type of quarter-symmetric
		non-metric connection. Given that $F(fY,Z)+F(Y,fZ)=0$ holds, the covariant derivative of $F$ is given by  
		\begin{equation*}
			\begin{split}
				2\,(\nabla_XF)(Y,Z) =&\,2\,(\nabla^g_XF)(Y,Z)
				+2\,\pi(X)F(Y,Z) \\
				& +\pi(Y)F(X,Z) -\pi(Z)F(X,Y) +g(X,Y)F(P,Z) -g(X,Z)F(P,Y).
			\end{split}
		\end{equation*}
		
		iii) If the torsion tensor is totally skew-symmetric in the form $T=F\wedge\pi$, i.e.
		\begin{equation*}
			T(X,Y,Z)=F(X,Y)\pi(Z) + F(Y,Z)\pi(X)+F(Z,X)\pi(Y),
		\end{equation*}
		where $\pi$ is a one-form and $F$ is the fundamental two-form, and the covariant derivative of $g$ is given by 
		\begin{equation*}
			(\nabla_X g)(Y,Z)=-\pi(X)g(Y,Z)-\pi(Y)g(X,Z)-\pi(Z)g(X,Y),
		\end{equation*}
		then $\nabla$ is the Codazzi connection with a 3-form torsion tensor  follows from Corollary~\ref{thm:codazzicon3-form} and it is given by 
		$$ 	
		2\,g(\nabla_XY,Z)=2\,g(\nabla^g_XY,Z) 
		+\pi(X)G(Y,Z)+\pi(Y)G(Z,X) +\pi(Z)G(X,Y).
		$$	
	\end{example}
	
	In his attempt to construct a unified field theory,
	A.~Einstein \cite{Ein} considered a manifold
	$(M,G=g+F)$, where $g$ is a pseudo-Riemannian 
	metric (associated with gravitation) and $F\ne0$ is a skew-symmetric tensor (associated with electromagnetism), equipped with a linear connection $\nabla\ne\nabla^g$ with torsion $T$ satisfying
	\begin{equation}\label{metein}
		(\nabla_XG)(Y,Z)=-G(T(X,Y),Z),
	\end{equation}
	called an \textit{Einstein metricity condition}, 
	see \cite{IZ1,rst-63}.
	A manifold $(M,G=g+F)$ equipped with an Einstein connection $\nabla$, see \eqref{metein}, is called an NGT space. An NGT space satisfies \eqref{eq:GQSM} with $\alpha=2$ and $h=G$. 
	
	The equation \eqref{metein} can be presented in the following form, see \cite{IZ1}:
	\begin{equation}\label{metein1}
		(\nabla_X(g+F))(Y,Z)=-T(X,Y,Z)-T(X,Y,fZ),
	\end{equation}
	where $F(X,Y)=g(X,fY)$.
	Using \eqref{metric}, \eqref{E-def-f} and \eqref{E-nablaP-S0}, we deduce from \eqref{metein1} the following, see \cite{IZ1}:
	\begin{align}\label{ein6}
		2\,(\nabla_X\,g)( Y,Z)
		&= T(Z,X, (I+{f})Y)-T(X,Y,(I+{f})Z) ,\\
		\label{ein5}
		2\,(\nabla_X\,F)(Y,Z)&=-T(Z,X, (I+{f})Y)-T(X,Y,(I+{f})Z).
	\end{align}
	The Einstein connection $\nabla$ is represented in \cite{IZ1} as
	\begin{align}\label{genconein}
		2\,g(\nabla_XY,Z) =2\,g(\nabla^g_XY,Z) 
		+T(X,Y,Z) +T(X,Z,{f}Y) +T(Y,Z,{f}X).
	\end{align}
	
	\begin{proposition}
		For the Einstein connection the following relation holds: 
		\begin{equation}\label{eq:covderLCofF2}
			G(Y,K_XZ)+G(K_YX,Z) = (\nabla^g_XF)(Y,Z) .
		\end{equation}
	\end{proposition}
	
	\begin{proof}
		From \eqref{E-T-K} and \eqref{metein} we have
		$$
		(\nabla_XG)(Y,Z)=-G(K_XY,Z)+G(K_YX,Z).
		$$
		On the other hand, we also have
		\begin{align}\label{eqcovderofDK}
			\notag
			(\nabla_XG)(Y,Z)
			&=XG(Y,Z)-G(\nabla_XY,Z)-G(Y,\nabla_XZ) \\
			&= (\nabla^g_XF)(Y,Z)-G(K_XY,Z)-G(Y,K_XZ).
		\end{align}
		By combining the previous two equations, we obtain \eqref{eq:covderLCofF2}.
	\end{proof}
	
	\begin{definition}\rm
		A linear connection $\nabla$ on $M$ is said
		to satisfy the \textit{$f$-$T$-condition}
		if its torsion (0,3)-tensor $T$ satisfies
		\begin{equation}\label{eq:f-torsionc2}
			T(fX,Y,Z)=T(X,fY,Z)=T(X,Y,fZ).
		\end{equation}
	\end{definition}
	
	The following theorem gives the relation between the $f$-$T$-condition \eqref{eq:f-torsionc2} and the metricity of the Einstein connection.
	
	\begin{theorem}\label{thm:NGT3formandfcondition2}
		Let the torsion $(0,3)$-tensor $T$ of an Einstein
		connection $\nabla$ be a $3$-form. Then it satisfies
		the $f$-$T$-condition \eqref{eq:f-torsionc2} if and only if $\nabla g=0$.
	\end{theorem}
	
	\begin{proof}
		If the torsion tensor of the Einstein connection is a 3-form, then $T(X,Z,fY)=-T(X,fY,Z)$ and equation \eqref{ein6} gives 
		$$
		2(\nabla_X g)(Y,Z)=  (T(X,f\,Y,Z) -T(X,Y,f\,Z)).
		$$
		Hence $\nabla g=0$ if and only if $T(X,fY,Z)=T(X,Y,fZ)$. 
		For a $3$-form $T$ this already gives 
		$$
		T(fX,Y,Z)=-T(Y,fX,Z)=-T(Y,X,fZ)=T(X,Y,fZ),
		$$ 
		i.e., the torsion tensor $T$ satisfies the $f$-$T$-condition \eqref{eq:f-torsionc2}.
	\end{proof}
	
	\begin{remark}\rm
		A $(0,k)$-tensor $B$, $k\geq2$, is called
		\textit{pure tensor with respect to} a (1,1)-tensor $f$, see \cite{salimov2013}, if
		\[
		B(fX_1,X_2,\ldots,X_k)
		=B(X_1,fX_2,\ldots,X_k)
		=\ldots
		=B(X_1,X_2,\ldots,fX_k) .
		\]
		The $(0,3)$-torsion tensor $T$ satisfying 
		\eqref{eq:f-torsionc2} is a pure tensor.
	\end{remark}

	\section{Connections on Nonsymmetric Riemannian Manifolds}
	\label{sec4}
	
	In this section, we establish the main characterization results for instein-Codazzi connections, SMAT-connections and weighted Codazzi connections on nonsymmetric Riemannian manifolds. By expressing the defining conditions in terms of the difference tensor $K$, we obtain several equivalent criteria that clarify the geometric structure of these connections. These results provide a foundation for the subsequent developments and applications discussed later in the paper.

	\subsection{Einstein-Codazzi Connection}
	\label{sec:4.1}
	
	In this part, we consider connections on nonsymmetric
	Riemannian manifolds that are simultaneously
	Einstein and Codazzi connections. We call such
	connections \textit{Einstein-Codazzi connections}.
	
	\begin{example}\rm
		If an Einstein connection $\nabla$ has 3-form torsion tensor and satisfies the $f$-$T$-condition, then by Theorem~\ref{thm:NGT3formandfcondition2} we have $\nabla g=0$.
		Hence the Einstein connection with totally skew-symmetric torsion tensor and $f$-$T$-condition is a metric Codazzi connection.
	\end{example}
	
	The following (0,3)-tensor $S$ on $(M,G=g+F)$ 
	is skew-symmetric with respect to first two arguments:
	\begin{equation}\label{E-tensorS}
		S(X,Y,Z):=T(X,Y,Z)+T(X,Y,fZ).
	\end{equation}
	
	\begin{lemma}\label{L-2S}
		Let $\nabla$ be a linear connection with torsion $T$ on $(M,G=g+F)$. Then the tensor \eqref{E-tensorS} is a $3$-form if and only if
		\begin{equation}\label{E-EinCodT}
			2\,S(X,Y,Z)-S(Z,X,Y)-S(Y,Z,X)=0.
		\end{equation}
	\end{lemma}
	
	\begin{proof}
		Let \eqref{E-EinCodT} hold. 
		Taking cyclic permutations of $X,Y,Z$,
		we obtain the following two equations:
		\begin{align}\label{E-S-cycled}
			\begin{aligned}
				2\,S(Y,Z,X)-S(X,Y,Z)-S(Z,X,Y)&=0,\\
				2\,S(Z,X,Y)-S(Y,Z,X)-S(X,Y,Z)&=0.
			\end{aligned}
		\end{align}
		Subtracting the first equation of \eqref{E-S-cycled} from \eqref{E-EinCodT}, yields
		$S(X,Y,Z)=S(Y,Z,X)$.
		Similarly, subtracting the second equation of \eqref{E-S-cycled} from \eqref{E-EinCodT}, yields
		$S(X,Y,Z)=S(Z,X,Y)$.
		Consequently, 
		\begin{align}\label{E-S-3form}
			S(X,Y,Z)=S(Y,Z,X)=S(Z,X,Y).
		\end{align}
		By \eqref{E-S-3form} and the skew-symmetry of $S$ with respect to first two arguments, $S$ is a 3-form.
		
		Conversely, let $S$ be a 3-form, then \eqref{E-S-3form} is true. Therefore, \eqref{E-EinCodT} is also true.
	\end{proof}
	
	We characterize Einstein-Codazzi connections using their torsion tensor. 
	
	\begin{theorem}\label{Th-08}
		Let $\nabla$ be an Einstein connection on $(M,G=g+F)$. Then $\nabla$ is a Codazzi connection if and only if 
		the tensor $S: (X,Y,Z) \to T(X,Y,Z+fZ)$, see \eqref{E-tensorS}, is a 3-form,
		therefore, 
		\begin{equation}\label{eq:EinCodT}
			T(X,Y,Z+fZ) =T(Z,X,Y+fY).
		\end{equation}
	\end{theorem}
	
	\begin{proof}
		For an Einstein connection, from \eqref{genconein} and \eqref{ein6} we obtain 
		\begin{align}\label{eq:ein62}
			\nonumber 
			2\,(\nabla_Y g)( X,Z) - 2\,(\nabla_X g)( Y,Z) =
			&\, 2\,T(X,Y,Z) -T(Z,X,Y) +2\,T(X,Y,{f}Z) \\ 
			\nonumber 
			& -T(Z,X,{f}Y) -T(Y,Z,X) -T(Y,Z,{f}X) \\
			=&\, 2\,S(X,Y,Z)-S(Z,X,Y)-S(Y,Z,X) .
		\end{align}
		If 
		the Einstein connection $\nabla$ is a Codazzi connection, then from \eqref{genconein} and \eqref{eq:ein62} we obtain
		\eqref{E-EinCodT}.
		By Lemma~\ref{L-2S}, the tensor \eqref{E-tensorS} is a $3$-form. Therefore, \eqref{eq:EinCodT} is true.
		
		Conversely, let $S$ be a 3-form. Then \eqref{eq:EinCodT} and \eqref{ein6} yield $\nabla g=0$. Hence, $\nabla$ is a Codazzi connection.
	\end{proof}
	
	Comparing the equations \eqref{ein6} and \eqref{eq:EinCodT}, Theorem~\ref{Th-08} implies the following.

	\begin{corollary}
		An Einstein connection $\nabla$ on $(M,G=g+F)$ is a Codazzi
		connection if and only if $\nabla g=0$.
	\end{corollary}
	
	In the following example we do not assume a priori that the torsion tensor $T$ is totally skew-symmetric. Instead, starting from the Einstein-Codazzi condition, we show that $T$ is totally skew-symmetric and that the  almost Hermitian manifold is nearly K\"ahler. 
	Moreover, the relations
	\[
	T=-\frac13\,\mathrm{d}F,\qquad \nabla g=0,
	\]
	and
	\[
	g(\nabla_XY,Z)=g(\nabla^g_XY,Z)
	-\frac16\,\mathrm{d}F(X,Y,Z)
	\]
	coincide with those obtained in \cite{IZ1}.
	Thus, we recover Theorem 3.3 of \cite{IZ1} under the
	Einstein-Codazzi condition, without assuming the total
	skew-symmetry of the torsion tensor.
	
	\begin{example}
		\rm 
		Let $(M,G=g+F)$ be an almost Hermitian
		manifold, with $f^2=-I$, and let $\nabla$ be an Einstein-Codazzi connection with torsion tensor $T$. 
		By Theorem~\ref{Th-08}, the tensor $S$ in \eqref{E-tensorS} is a 3-form. Then 
		$$
		S(X,Y,fZ) =T(X,Y,fZ) +T(X,Y,f^2Z)=T(X,Y,fZ) -T(X,Y,Z).
		$$
		Subtracting this equation from $S$, we obtain
		\begin{equation}\label{eq:EinCod-exT}
			2\,T(X,Y,Z)=S(X,Y,Z)-S(X,Y,fZ).
		\end{equation}
		It is easily verified that such a tensor $T$ solves \eqref{eq:EinCodT} and that, based on equation \eqref{ein6}, we have $\nabla g=0$. 
		
		Using \eqref{ein6} and \eqref{ein5} in \eqref{eq:IZ1},
		we get
		\begin{equation}\label{eq:covderLCofF}
			\begin{split}
				2\,(\nabla^g_X\,F)(Y,Z) =&\, T(X,Z,Y)-T(X,Y,Z) -T(X,fY,{f}Z)+T(X,fZ,{f}Y) \\ 
				& +T(Y,fZ,{f}X)-T(Z,fY,{f}X).
			\end{split}
		\end{equation}
		Substituting \eqref{eq:EinCod-exT} into
		\eqref{eq:covderLCofF} and using $f^{2}=-I$ one obtains, 
		\begin{equation}\label{eq:ngF}
			\begin{aligned}
				(\nabla^{g}_XF)(Y,Z)=&
				-\frac12\,\Big(S(X,Y,Z)+S(X,fY,fZ)\Big)\\
				&+\frac14\,\Big(S(X,Y,fZ)-S(X,Z,fY)
				+S(fX,Y,fZ)-S(fX,Z,fY) \Big).
			\end{aligned}
		\end{equation}
		On the other hand, differentiating $f^{2}=-I$ gives
		$(\nabla^{g}_Xf)f+f(\nabla^{g}_Xf)=0$, i.e., a condition 
		$(\nabla^{g}_XF)(fY,Z)=(\nabla^{g}_XF)(Y,fZ)$
		is satisfied by every almost Hermitian manifold.
		Imposing this in
		\eqref{eq:ngF} gives
		\[
		S(X,fY,fZ)=-S(X,Y,Z),
		\]
		from where we also have $S(X,Y,fZ)=S(fX,Y,Z)$ and
		$S(fX,Y,fZ)=-S(X,Y,Z)$, which means that our tensor $S$ satisfies the $f$-$T$-condition \eqref{eq:f-torsionc2}. Therefore, \eqref{eq:ngF} reduces to
		$(\nabla^{g}_XF)(Y,Z)=-T(X,Y,Z)$,
		and we conclude that $T$ and $\nabla^{g}F$ are totally skew-symmetric. Since $(\nabla^{g}_XF)(Y,Z)=-g\bigl((\nabla^{g}_Xf)Y,Z\bigr)$, skew-symmetry in $X$ and $Y$ means $(\nabla^{g}_Xf)X=0$, i.e., $(M,G=g+F)$ is nearly K\"ahler; it is strict when $T\ne0$.
		Using the foregoing in \eqref{genconein}, we get the following Einstein-Codazzi connection:
		\begin{equation*} 
			g(\nabla_XY,Z)=g(\nabla^{g}_XY,Z)+\frac12\,T(X,Y,Z),
			\qquad\text{equivalently,}\qquad
			\nabla_XY=\nabla^{g}_XY+\frac12\,(\nabla^{g}_Xf)Y .
		\end{equation*}
		Since $T=-\frac13\,\mathrm{d}F$, we also have
		\[
		g(\nabla_XY,Z)=g(\nabla^g_XY,Z)-\frac16\,\mathrm{d}F(X,Y,Z).
		\]
		Moreover, it can easily be verified that $\nabla F=-S$  holds.
	\end{example}

	\subsection{SMAT-Connections on Nonsymmetric Riemannian Manifolds}
	\label{sec:4.2}

	In this section, we study SMAT-connections on
	nonsymmetric Riemannian manifolds and obtain
	explicit formulas for the connection and
	the covariant derivative of the fundamental two-form.
	
	\begin{definition}\rm
		Let $(M,G=g+F)$ be a nonsymmetric Riemannian manifold. 
		A connection on $(M,G=g+F)$ that satisfies 
		(see \eqref{eq:SMAT-coda} with $\alpha=1$)
		\begin{equation}\label{eq:SMAT-cod}
			(\nabla_X\,g)(Y,Z) - (\nabla_Y\,g)(X,Z) = - g(T(X,Y),Z).
		\end{equation} 
		is called a \textit{SMAT-connection} on a nonsymmetric Riemannian manifold.
	\end{definition}
	
	\begin{theorem} 
		The SMAT-connection $\nabla$ on a nonsymmetric Riemannian manifold $(M,G=g+F)$ is uniquely determined by its torsion tensor~$T$ and $\nabla g$, by the equation
		\begin{equation*}
			2\,g(\nabla_XY,Z)=2\,g(\nabla^g_XY,Z) 
			- T(Y,Z,X) - (\nabla_X\,g)(Y,Z),
		\end{equation*}
		and the difference $(0,3)$-tensor satisfies 
		\eqref{eq:SMAT-cod-K}. 
		The covariant derivative $\nabla F$ of the skew-symmetric part $F$ of $G$ is given~by
		\begin{align}\label{eq:covderFSMAT-conK}
			(\nabla_XF)(Y,Z)= (\nabla^g_XF)(Y,Z) +K(X,Z,fY) -K(X,Y,fZ).
		\end{align}
	\end{theorem}
	
	\begin{proof}
		The first equation is proved using \eqref{eq:SMAT-cod}, the fact that for such a connection the torsion tensor satisfies the cyclic identity \eqref{eq:ttcyclicsym}, and \eqref{eq:IZ1}. 
		Further, from \eqref{eq:SMAT-cod} we have 
		\begin{align*}
			(\nabla_X\,g)(fY,Z) & - (\nabla_{fY}\,g)(X,Z) = - g(T(X,fY),Z), \\
			(\nabla_{fZ}\,g)(X,Y) & - (\nabla_X\,g)(Y,fZ) = - g(T(fZ,X),Y), \\
			(\nabla_Y\,g)(X,fZ) & = (\nabla_{X}\,g)(Y,fZ)  + g(T(X,Y),fZ), \\
			(\nabla_Z\,g)(X,fY) & = (\nabla_X\,g)(Z,fY)  + g(T(X,Z),fY).
		\end{align*}
		Substituting the previous equations into \eqref{eq:IZ1} gives 
		\begin{align*}
			(\nabla_XF)(Y,Z)= (\nabla^g_XF)(Y,Z)
			-\frac12\Big(
			T(fZ,Y,X)+T(Z,fY,X)
			+(\nabla_Xg)(fY,Z)-(\nabla_{X}g)(Y,fZ)\Big),
		\end{align*}
		{ or, equivalently}, \eqref{eq:covderFSMAT-conK}.
	\end{proof}
	
	Now we will consider a connection on a nonsymmetric Riemannian manifold that is simultaneously Einstein and SMAT-connection, and we will call it an
	\textit{Einstein SMAT-connection}.
	
	If we assume that the Einstein connection \eqref{genconein} is a SMAT-connection, then from \eqref{eq:ein62} we obtain
	\begin{equation}\label{eq:problem1}
		T(X,Z,Y) -T(Y,Z,X)+2T(X,Y,{f}Z)+T(X,Z,{f}Y) -T(Y,Z,{f}X)=0.
	\end{equation}
	Using cyclic identity for $T$, i.e. \eqref{eq:ttcyclicsym}, the equation \eqref{eq:problem1} reduces to the following:
	\begin{equation}\label{eqESMAT1}
		T(X,Y,(I+2f)Z)+T(X,Z,{f}Y)-T(Y,Z,{f}X)=0.
	\end{equation}
	Using the following identity
	$$
	T(X,Z,{f}Y)     -T(Y,Z,{f}X)=T(X,Y,fZ)-(T(X,Y,fZ)+T(Y,Z,fX)+T(Z,X,fY)),
	$$
	equation \eqref{eqESMAT1} takes the form 
	\begin{equation*}
		T(X,Y,(I+3f)Z)=   T(X,Y,fZ)+T(Y,Z,fX)+T(Z,X,fY),
	\end{equation*}
	from which it is very easy to prove the following statement.
	
	\begin{corollary}
		For an Einstein SMAT-connection, the tensor $T(X,Y,(I+3f)Z)$ is a 3-form. 
	\end{corollary}
	
	In addition to the equation \eqref{eqESMAT1}, the torsion tensor for the Einstein SMAT-connection satisfies equation \eqref{ein5}, i.e.  \eqref{eq:covderLCofF}, which reduces as follows.
	\begin{corollary}
		For an Einstein SMAT-connection, $\mathrm{d}F=0$ holds and $\nabla^gF$ 
		satisfies the equation
		\begin{equation}\label{eq:covderLCofESMAT}
			\begin{split}
				2\,(\nabla^g_X\,F)(Y,Z) =&\,    T(Y,Z,X)+T(fY,fZ,X)+T(Y,fZ,fX)+T(fY,Z,fX).
			\end{split}
		\end{equation}
	\end{corollary}
	\begin{proof}
		From \eqref{eq:ttcyclicsym} we have
		$$
		T(X,fY,fZ)+T(fY,fZ,X)+T(fZ,X,fY)=0,
		$$
		from which it follows
		$$
		T(X,fY,fZ)-T(X,fZ,fY)=-T(fY,fZ,X).
		$$
		By substituting the last identity into \eqref{eq:covderLCofF} and using cyclic identity \eqref{eq:ttcyclicsym}, we obtain \eqref{eq:covderLCofESMAT}. By cyclically summing equation \eqref{eq:covderLCofESMAT}, we obtain $\mathrm{d}F=0$.
	\end{proof}
	
	The closedness of the tensor $F$ implies the following consequence.
	
	\begin{corollary}
		Let $({M}, G=g+F)$ be a nonsymmetric Riemannian manifold with the Einstein SMAT-connection and $F$ be a non-degenerate 2-form. If the manifold ${M}$ is even-dimensional, then the pair $({M}, F)$ is a symplectic manifold.
	\end{corollary}

\begin{example}\rm
	If we take  
	\begin{equation*}
		(\nabla_X\,g)(Y,Z) = \pi(Y)g(X,fZ)+\pi(Z)g(X,fY),
	\end{equation*}
	then from \eqref{eq:SMAT-cod} we obtain
	$$T(X,Y,Z)=\pi(Y)g(fX,Z) - \pi(X)g(fY,Z) +2 \pi(Z)g(fX,Y), $$
	where $\pi$ is a 1-form with associated vector $P$. We can easily verify that the torsion tensor satisfies the cyclic identity. Substituting the previous equations into \eqref{E-Th004a}  with $\alpha=1$ we get the following SMAT-connection:
	\begin{equation*}
		\nabla_X Y= \nabla^g_X Y - \pi(X)fY+g(fX,Y)P \quad\Longleftrightarrow \quad
		K_XY =- \pi(X)fY+g(fX,Y)P.
	\end{equation*}
	The previous equation 
	gives the following representation of covariant derivative of the two-form $F$:
	\begin{equation*}
		(\nabla_XF)(Y,Z)=(\nabla^g_XF)(Y,Z)-  \pi(fY)g(X,fZ) -\pi(fZ)g(fX,Y).
	\end{equation*}
	If we take $\pi$ to be the characteristic
	1-form of a (weak) almost (para-)contact
	metric manifold, then $\pi\circ f=0$.
	Consequently, we obtain $\nabla F=\nabla^g F$.
\end{example}

The preceding connections can also be
characterized by linear conditions on
the difference tensor $K$.

\begin{proposition}
	Let $\nabla$ be a linear connection on a nonsymmetric Riemannian manifold $(M,G=g+F)$.
	\begin{enumerate}
		\item The connection $\nabla$ is Codazzi
		if and only if
		\begin{equation*}
			K(X,Y,Z)+K(X,Z,Y) =K(Y,X,Z)+K(Y,Z,X).
		\end{equation*}
		
		\item The connection $\nabla$ is SMAT
		if and only if
		\begin{equation*}
			K(X,Z,Y)=K(Y,Z,X).
		\end{equation*}
		
		\item 
		The connection $\nabla$ is Einstein if and only if
		
		\begin{equation}\label{eq:K-EinsteinK}
			K(Y,X,(I+f)Z)+K(X,Z,(I-f)Y) = (\nabla^g_XF)(Y,Z).
		\end{equation}
		
	\end{enumerate}
\end{proposition}

\begin{proof}
	The first two statements follow from
	Lemma~\ref{L-001} and the definitions
	of Codazzi and SMAT connections.
	From \eqref{eq:covderLCofF2} we obtain \eqref{eq:K-EinsteinK}.
\end{proof}

We introduce
the following vector spaces of difference tensors
at a point $p\in M$:
\[
\begin{aligned}
	\mathcal K_C(p)
	&=\{K\in (T_p^*M)^{\otimes 3}:
	K(X,Y,Z)+K(X,Z,Y)=K(Y,X,Z)+K(Y,Z,X)\},\\
	\mathcal K_S(p)
	&=\{K\in (T_p^*M)^{\otimes 3}:
	K(X,Z,Y)=K(Y,Z,X)\}.
\end{aligned}
\]

\begin{proposition}
	Let $n=\dim M$. At each point of $M$,
	the difference tensors of Codazzi and
	SMAT connections form linear subspaces
	of dimension
	$\frac13\,n(2n^2+1)$
	and
	$\frac12\,n^2(n+1)$,
	respectively. Their intersection consists exactly
	of totally symmetric $(0,3)$-tensors
	and has dimension
	$\frac16\,n(n+1)(n+2)$.
\end{proposition}

\begin{proof}
	For Codazzi connections, the tensor
	\(
	K(X,Y,Z)+K(X,Z,Y)
	\)
	is totally symmetric. Hence $K$ is
	determined by a totally symmetric
	tensor and a tensor skew-symmetric
	in the last two arguments. We~obtain
	\[
	\dim\mathcal K_C =\binom{n+2}{3}+n\binom n2
	=\frac13\,n(2n^2+1).
	\]
	For SMAT connections, $K$ is symmetric
	in the first and third arguments.
	Thus
	\[
	\dim\mathcal K_S =n\binom{n+1}{2} =\frac12\,n^2(n+1).
	\]
	If both conditions hold, the Codazzi
	condition together with the SMAT
	symmetry implies that $K$ is totally
	symmetric. Conversely, every totally
	symmetric $K$ satisfies both conditions.
	Therefore,
	$\mathcal K_C\cap\mathcal K_S
	=S^3(T^*M)$,
	and the last dimension formula follows.
\end{proof}

\begin{remark}\rm
	i) For Einstein connections, equation \eqref{eq:K-EinsteinK} defines, provided it is nonempty, an affine subspace of difference tensors $K$. If $\nabla^gF=0$, the system is homogeneous and its solutions form a linear subspace. 
	
	ii) At a point of $M$, the difference tensors of non-Codazzi weighted SMAT-connection, i.e. $\alpha\ne0$, form a linear subspace of dimension $\frac12\,n^2(n+1)$.
\end{remark}

\subsection{Weighted Codazzi Connections}
\label{sec:4.3}

If we take $h=G=g+F$ in \eqref{eq:GQSM} then we obtain
a \textit{weighted Codazzi connection} 
\begin{equation}\label{eq:quasi-CodazziGRn}
	(\nabla_X\,G)(Y,Z) - (\nabla_Y\,G)(X,Z) = -\alpha\, G(T(X,Y),Z).
\end{equation}
From equation \eqref{metein} we obtain 
\eqref{eq:quasi-CodazziGRn} with $\alpha=2$,
which means that the Einstein connection is an example of a weighted Codazzi connection with $\alpha=2$, and a manifold equipped with this connection is an example of a weighted quasi-statistical manifold.

\begin{proposition}\label{thmNGTandQC}
	Every NGT space is a weighted quasi-statistical manifold with $\alpha=2$ and $h=G$.
\end{proposition}

However the converse is false, i.e. equation \eqref{eq:quasi-CodazziGRn} with $\alpha=2$ does not always give \eqref{metein}. Let us demonstrate this with the following example.

\begin{example}\label{exSSnm2}\rm
	Let $(M,G)$ be a nonsymmetric Riemannian manifold with $\nabla^g F=0$ endowed with semi-symmetric non-metric connection given by
	\begin{equation}\label{eqSSnm2}
		\nabla_X Y = \nabla^g_X Y +\pi(X)Y, \quad \pi\ne0
		\quad\Longleftrightarrow \quad
		K_XY = \pi(X)Y.
	\end{equation} 
	By \eqref{E-T-K}, the torsion of this $\nabla$ is $T(X,Y)=\pi(X)Y-\pi(Y)X$. Taking into account that $\nabla^g g=0$, we~get
	$$ 
	(\nabla_X G)(Y,Z)=-2\pi(X)G(Y,Z),
	$$
	and by comparing with \eqref{metein1} we see that this connection $\nabla$ is not Einstein's. On the other hand, based on the previous equation, we get
	\begin{equation*} 
		(\nabla_X\,G)(Y,Z) - (\nabla_Y\,G)(X,Z) +\alpha\, G(T(X,Y),Z) = (\alpha-2)G(T(X,Y),Z).
	\end{equation*}
	For $\alpha=2$, we get an equation 
	\eqref{eq:quasi-CodazziGRn} with $\alpha=2$
	that is, the semi-symmetric connection $\nabla$ given by \eqref{eqSSnm2} is an example of a weighted Codazzi connection that is not an Einstein connection.
\end{example}

\begin{remark}\rm
	Although the connections used in Examples~\ref{exSSnm1b}\,i) and \ref{exSSnm2} have the same name, we note that they are different, as can be seen from their equations.
\end{remark}


{
	\begin{proposition}
		For a weighted Codazzi connection the following equation is valid: 
		\begin{equation*}
			\begin{split}
				(\nabla^g_X F)(Y,Z)-(\nabla^g_Y F)(X,Z)
				&=(1-\alpha)\big(K(X,Y,Z)-K(Y,X,Z)+K(X,Y,fZ)-K(Y,X,fZ)\big)\\
				&\quad+K(X,Z,Y)-K(X,Z,fY)-K(Y,Z,X)+K(Y,Z,fX).
			\end{split}
		\end{equation*}
	\end{proposition}
	
	\begin{proof}
		By splitting $G=g+F$ in \eqref{eq:quasi-CodazziGRn} and using the equality
		$$
		G(T(X,Y),Z)=T(X,Y,Z)+T(X,Y,fZ),
		$$
		we get
		\begin{equation}\label{eq:quasiCodazzi-split}
			(\nabla_Xg)(Y,Z)-(\nabla_Yg)(X,Z)+(\nabla_XF)(Y,Z)-(\nabla_YF)(X,Z) =-\alpha\bigl(T(X,Y,Z)+T(X,Y,fZ)\bigr).
		\end{equation}
		On the other hand, using $G=g+F$, we also have
		$$
		G(K_X Y, Z) = K(X,Y,Z) + K(X,Y,fZ) \;\; \mbox{and} \;\; G(Y, K_X Z) = K(X,Z,Y) - K(X,Z,fY),
		$$ 
		and the required statement can be proven by combining equations \eqref{eqcovderofDK} and \eqref{eq:quasi-CodazziGRn}.
	\end{proof}
}

\begin{theorem} 
	Let $(M,G=g+F)$ be a nonsymmetric Riemannian manifold equipped with a weighted Codazzi connection $\nabla$. 
	Then $\nabla$ is  uniquely determined by its torsion $T$ and by $\nabla g$, 
	\begin{equation}\label{eqqCC}
		\begin{split}
			2\,g(\nabla_XY,Z) =&\, 2\,g(\nabla^g_XY,Z) 
			-\frac{\alpha-2}{2}\Big(T(X,Y,Z) + T(Z,X,Y)-T(Y,Z,X)\Big)
			- (\nabla_Xg)(Y,Z) \\ 
			& -(
			{\nabla}^g_{X}F)(Y,Z) - \frac{\alpha-1}{2}\Big( {T}(X,Y,fZ) + {T}(Z,X,fY)\Big) +\frac{\alpha}{2}\,T(Y,Z,fX) \\ 
			& +\frac{1}{2}\Big({T}(fZ,X,Y) + {T}(fZ,Y,X) +{T}(X,fY,Z) + {T}(Z,fY,X)\Big) \\ 
			& +\frac{1}{2}\Big( ({\nabla}_{X}g)(fY,Z) - ({\nabla}_{X}g)(Y,fZ) - ({\nabla}_{Y}g)(fZ,X) 
			+ ({\nabla}_{Z}g)(fY,X) \\ 
			& + ({\nabla}_{fZ}g)(Y,X) - ({\nabla}_{fY}g)(Z,X)\Big),
		\end{split}
	\end{equation}
	{
		and the difference $(0,3)$-tensor satisfies the linear equation}
	\begin{align*}
		&\big(\frac\alpha2 - 1\Big)\Big(K(X,Z,fY)+K(Y,X,Z)-K(Z,X,Y)-K(Z,Y,X)+K(Y,Z,X) -K(X,Y,fZ)\Big) \\
		&{+}\frac\alpha2\Big(K(X,Z,Y){+}K(Y,X,fZ){-}K(Z,X,fY) 
		{-}K(Z,Y,fX){+}K(Y,Z,fX){-}K(X,Y,Z)\Big) 
		= (\nabla^g_X F)(Y,Z).
	\end{align*}
\end{theorem}

\begin{proof}
	From \eqref{eq:quasiCodazzi-split} we have
	\begin{align}\label{eqqC2}
		(\nabla_XF)(Y,Z)-(\nabla_YF)(X,Z)
		&= (\nabla_Yg)(X,Z) -(\nabla_Xg)(Y,Z) 
		-\alpha\bigl(T(X,Y,Z)+T(X,Y,fZ)\bigr), \\
		\label{eqqC3}
		(\nabla_YF)(Z,X)-(\nabla_ZF)(Y,X)
		& = (\nabla_Zg)(Y,X) -(\nabla_Yg)(X,Z) -\alpha\bigl(T(Y,Z,X)+T(Y,Z,fX)\bigr), \\ \label{eqqC4}
		(\nabla_ZF)(X,Y)-(\nabla_XF)(Z,Y)
		& = (\nabla_Xg)(Z,Y) -(\nabla_Zg)(X,Y) -\alpha\bigl(T(Z,X,Y)+T(Z,X,fY)\bigr).
	\end{align}
	If we add the equations \eqref{eqqC2} and \eqref{eqqC4} and then subtract \eqref{eqqC3}, using the property of symmetry and anti-symmetry for $g$ and $F$, we get
	\begin{align}\label{eqqC5}
		\notag	
		2(\nabla_XF)(Y,Z) =&\ 2(\nabla_Yg)(X,Z) -2(\nabla_Zg)(X,Y) -\alpha\bigl(T(X,Y,Z)+T(Z,X,Y) - T(Y,Z,X)\bigr) \\
		& -\alpha\bigl(T(X,Y,fZ)+T(Z,X,fY) - T(Y,Z,fX)\bigr).
	\end{align}
	Using the expression (2.5) from \cite{IZ1} for the covariant derivative of $F$, the equation \eqref{eqqC5} reduces to
	\begin{equation*}
		\begin{split}
			(\nabla_Yg)(X,Z) - (\nabla_Zg)(X,Y) 
			=&\, (\nabla^g_{X}F)(Y,Z) +\frac{\alpha-1}{2}\Big({T}(X,Y,fZ) 
			+{T}(Z,X,fY)\Big) \\ 
			& + \frac{\alpha}{2}\Big(T(X,Y,Z)+T(Z,X,Y) - T(Y,Z,X) 
			- T(Y,Z,fX)\Big) \\ 
			& -\frac{1}{2}\Big({T}(fZ,X,Y) +{T}(fZ,Y,X) +{T}(X,fY,Z) +{T}(Z,fY,X) \Big) \\ 
			& - \frac{1}{2}\Big( ({\nabla}_{X}g)(fY,Z) - ({\nabla}_{X}g)(Y,fZ) - ({\nabla}_{Y}g)(fZ,X) \Big) \\ 
			& - \frac{1}{2} \Big( ({\nabla}_{Z}g)(fY,X) + ({\nabla}_{fZ}g)(Y,X) - ({\nabla}_{fY}g)(Z,X) \Big).
		\end{split}
	\end{equation*}
	Finally, by replacing the previous expression in \eqref{eq:IZ1}, we complete the proof of \eqref{eqqCC}. From \eqref{eqqCC}, using Lemma~\ref{L-001}, we get the required equation for $K$.
\end{proof}

\begin{example}\rm 
	Let $(M^{2n+1},f,\xi,\eta,g)$
	be a Kenmotsu manifold,
	i.e., an almost contact metric manifold satis\-fying
	\begin{equation*}
		(\nabla^{g}_X f)Y=g(f X,Y)\xi-\eta(Y)f X , \qquad
		\nabla^{g}_X\xi=X-\eta(X)\xi.
	\end{equation*}
	If we take $\alpha\in\mathbb{R}\setminus\{0,1\}$ and 
	\begin{equation*}
		\begin{aligned}
			(\nabla_X g)(Y,Z) & = \frac{1}{\alpha-1}\Big(\eta(X)g(Y,Z)+\eta(Y)F(X,Z)+\eta(Z)F(X,Y)\Big), \\
			T(X,Y) &= \frac{1}{2(\alpha-1)}\Big(\eta(Y)X-\eta(X)Y\Big)
			+\frac{\alpha-2}{2\alpha(\alpha-1)}\Big(\eta(X)f Y-\eta(Y)f X\Big) +\frac{2}{\alpha-1}\,g(f X,Y)\,\xi,
		\end{aligned}
	\end{equation*}
	then, substituting these  equations into \eqref{eqqCC}, we obtain the weighted Codazzi connection
	\begin{equation}\label{eq:ex14-conn}
		\nabla_XY=\nabla^{g}_XY-\frac{1}{2(\alpha-1)}\,\eta(X)\,Y
		+\frac{\alpha-2}{2\,\alpha(\alpha-1)}\,\eta(X)\,f Y
		+\frac{1}{\alpha-1}\,g(f X,Y)\,\xi .
	\end{equation}
		Using Lemma~\ref{L-001} and 
		$g(fX,Y)=-F(X,Y)$ and $g(X,\xi)=\eta(X)$,
		we have
		\begin{align*}
			(\nabla_Xg)(Y,Z)
			&=-g(K_XY,Z)-g(K_XZ,Y)\\
			&=\frac{1}{\alpha-1}\eta(X)g(Y,Z)
			-\frac{\alpha-2}{2\alpha(\alpha-1)}
			\eta(X)\big(g(fY,Z)+g(fZ,Y)\big)\\
			&\quad-\frac{1}{\alpha-1}
			\big(g(fX,Y)\eta(Z)+g(fX,Z)\eta(Y)\big)\\
			&=\frac{1}{\alpha-1}\Big(
			\eta(X)g(Y,Z)+\eta(Y)F(X,Z)
			+\eta(Z)F(X,Y)\Big).
		\end{align*}
		Thus, a Kenmotsu manifold endowed with a connection \eqref{eq:ex14-conn} is an example of a weighted quasi-statistical manifold. 
		In particular, for $\alpha=2$, a direct computation gives
		
		\begin{equation*}
			\begin{aligned}
				\nabla_XY 
				& =\nabla^{g}_XY-\frac12\,\eta(X)\,Y+g(f X,Y)\,\xi, \\
				T(X,Y) & =\frac12\Big(\eta(Y)X-\eta(X)Y\Big)
				+2\,g(f X,Y)\,\xi, \\
				(\nabla_XG)(Y,Z)&=\eta(X)G(Y,Z)+2\eta(Z)F(X,Y),\\
				-G(T(X,Y),Z)&= \frac12\Big(\eta(X)G(Y,Z) -\eta(Y)G(X,Z)\Big)
				+2\eta(Z)F(X,Y),
			\end{aligned}
		\end{equation*}
		which means that this $\nabla$ is not an Einstein connection.  
		Thus, we got another example showing that the converse of Proposition~\ref{thmNGTandQC} does not hold. Unlike Example \ref{exSSnm2}, here we have $\nabla^g F\ne0$.
	\end{example}
	
	The next theorem extends the classical identity 
	$2K=-\nabla g$ of statistical manifolds, see Remark~\ref{rem:statistical-K}, to the case of nonsymmetric tensor $G$.  
	
	\begin{theorem} 
		Let $\nabla$ be a torsion-free connection on $(M,G=g+F)$. Then $\nabla$ is a weighted Codazzi connection  \eqref{eq:quasi-CodazziGRn} for any $\alpha$ if and only if
		\begin{equation}\label{eq:KG}
			2\,K(X,Y,Z)=-(\nabla_XG)(Y,Z).
		\end{equation}
		Additionally, the 2-form $F$ is closed.
	\end{theorem}
	\begin{proof} Let $\nabla$ be a weighted Codazzi connection  \eqref{eq:quasi-CodazziGRn}. For $T=0$, the equation  \eqref{eq:quasi-CodazziGRn} reads  $(\nabla_X\,G)(Y,Z) = (\nabla_Y\,G)(X,Z).$ This equation can also be written as $(\nabla_Y\,G)(Z,X) = (\nabla_Z\,G)(Y,X),$ from where it follows
		\begin{equation}\label{eqggFF}
			(\nabla_Y\,g)(Z,X) - (\nabla_Z\,g)(Y,X) =    (\nabla_Z\,F)(Y,X) - (\nabla_Y\,F)(Z,X) = (\nabla_XF)(Y,Z),  
		\end{equation}
		For a torsion-free connection, equations \eqref{eqqC2}-\eqref{eqqC4} imply
		\begin{equation}\label{eqFFF}
			(\nabla_XF)(Y,Z)= (\nabla_ZF)(Y,X)-(\nabla_YF)(Z,X).
		\end{equation}
		If we consider the equation \eqref{eqFFF}, from \eqref{eqggFF} we have
		\begin{equation*}
			(\nabla_Y\,g)(Z,X) - (\nabla_Z\,g)(Y,X)= (\nabla_XF)(Y,Z). 
		\end{equation*}
		On the other hand, for a torsion-free connection, from \eqref{eq:IZ1} we have
		\begin{equation}\label{eq:IZ1wQC}
			2  K(X,Y,Z) = 
			-(\nabla_X g)(Y,Z) -(\nabla_Y g)(Z,X) +(\nabla_Z g)(Y,X),
		\end{equation}
		and the combination of the previous two equations yields \eqref{eq:KG}.  
		
		Conversely, if a connection is torsion-free and \eqref{eq:KG} holds, then from \eqref{eq:IZ1wQC} we obtain
		\begin{equation*}
			(\nabla_X G)(Y,Z) =  (\nabla_X g)(Y,Z) 
			+(\nabla_Y g)(Z,X) -(\nabla_Z g)(Y,X) ,
		\end{equation*}
		and given that the right-hand side of the previous equation is symmetric by $X,Y$, we get 
		$(\nabla_X\,G)(Y,Z) = (\nabla_Y\,G)(X,Z)$, 
		which is precisely the condition for a torsion-free weighted Codazzi connection
		\eqref{eq:quasi-CodazziGRn}. 
		
		If the connection is torsion-free, then for a 2-form $F$ the following holds (see \cite[Eq.~(2.9)]{IZ1}):
		\begin{equation*}
			\mathrm{d}F(X,Y,Z)=  (\nabla_XF)(Y,Z)+(\nabla_YF)(Z,X)+(\nabla_ZF)(X,Y),
		\end{equation*}
		and from \eqref{eqFFF} we get $\mathrm{d}F=0$.
	\end{proof}

	\section{Conclusion}
	
	In this paper, we introduced a weighted quasi-statistical structure defined by equation \eqref{eq:GQSM}, which
	encompasses several known geometric structures as special cases. 
	Depending on the choice of $h$ and $\alpha$
	we obtain Codazzi, statistical, SMAT, and quasi-statistical connections, as well as connections related to Einstein's nonsymmetric geometry.
	
	We derived explicit formulas for these connections
	in terms of their torsion tensors and covariant derivative of the metric. In particular, we proved that an Einstein
	connection is Codazzi if and only if the symmetric part
	$g$ of $G$ is covariantly constant. We also showed that
	every NGT space is a weighted quasi-statistical manifold
	for $\alpha=2$ and $h=G$, while the converse does not
	hold in general. Several examples illustrate these
	results, including connections on almost Hermitian
	and Kenmotsu manifolds.
	
	The obtained results suggest some directions for further
	research. One possibility is to consider 
	\eqref{eq:GQSM} when $\alpha\ne{\rm const}$.
	Another direction is to apply
	Bochner's technique to the geometric structures considered here, similar to how it was applied to statistical manifolds~\cite{opozda2015} or 
	\cite{rov-125}. 
	The paper presents many examples of new connections, which can serve for the study of various geometric structures.
	
	\bigskip
	
	\noindent {\bf Acknowledgments}. 
	This work was partially supported by the Ministry of Education, Science and Technological Development of the Republic of Serbia, contract reg. no. 451-03-34/2026-03/200123 for Miroslav D. Maksimovi\'c, and contract reg. no. 451-03-
	34/2026-03/200124  for Milan Lj. Zlatanovi\'c.

\end{document}